\documentclass[11pt,a4paper,reqno]{amsart}%[a4,leqno,11pt]{jsarticle}%{amsart}%{jsarticle}
\usepackage{amsmath,amsthm,amssymb,amscd}
\usepackage{graphicx}
\usepackage{ulem}
\graphicspath{{./figures/}}

\usepackage{ascmac}

 \usepackage{bm}
\usepackage[usenames]{color}
\usepackage{enumerate}
\usepackage{bigints}
\usepackage{amsthm}
\theoremstyle{plain}
 \newtheorem{theorem}{Theorem}[section]

 \newtheorem{proposition}[theorem]{Proposition}
 
 \newtheorem*{fact*}{Fact}
 \newtheorem{lemma}[theorem]{Lemma}
 \newtheorem{corollary}[theorem]{Corollary}
 \theoremstyle{remark}
 \newtheorem{definition}[theorem]{Definition}
 \newtheorem{remark}[theorem]{Remark}
 
 \newtheorem{example}[theorem]{Example}
\numberwithin{equation}{section}

\renewcommand{\Re}{{\rm Re}}
\renewcommand{\Im}{{\rm Im}}

\newcommand{\inner}[2]{\left\langle{#1},{#2}\right\rangle}

\newcommand{\ord}{\operatorname{ord}}
\newcommand{\Nil}{\operatorname{Nil}_3}
\newcommand{\nil}{\mathfrak{nil}_3}

\usepackage{mathtools}
\mathtoolsset{showonlyrefs=true}%ref,eqrefしたものだけ番号が付く
\title[An index formula for curves on CMC surfaces and its application]{An index formula for curves on constant mean curvature surfaces and its application}%{A vertex theorem for curves on constant mean curvature surfaces and its application}
\author[S.Akamine]{Shintaro Akamine}
\address[Shintaro Akamine]{
College of Bioresource Sciences,
Nihon University, 
1866 Kameino, Fujisawa, Kanagawa, 252-0880, Japan}
\email{akamine.shintaro@nihon-u.ac.jp}
\thanks{The first author was supported by JSPS KAKENHI Grant Numbers 23K12979 and 24K06709.}

\author[H.Kiyohara]{Hirotaka Kiyohara}
\address[Hirotaka Kiyohara]{
Department of Mathematics Education, Osaka Kyoiku University, 4-698-1 Asahigaoka, Kashiwara, Osaka, 582-8582, Japan}
\email{kiyohara-h51@cc.osaka-kyoiku.ac.jp}
\date{\today}


\begin{document}
\maketitle

\begin{abstract}
We discuss boundary curves of constant mean curvature surfaces defined on multiply connected domains and study boundary points where the normal curvature coincides with the mean curvature or the geodesic torsion vanishes. We derive an index formula expressing the number of such points in terms of the total multiplicity of zeros of the Hopf differential in the interior and the Euler characteristic of the surface. In particular, when the domain is a disc, this yields a result analogous to the classical four-vertex theorem.
As an application, we establish theorems that estimate the number of singularities with prescribed diffeomorphism types on maximal surfaces in Minkowski space and in Lorentzian Heisenberg group.
\end{abstract}

%%%%%%%%
\section{Introduction}\label{Sec.Intro}

A classical theorem of Hopf states that every immersed constant mean curvature sphere in Euclidean three-space $\mathbb{E}^3$ is totally umbilic \cite{Hopf}.  The essential object in its proof is the Hopf differential.  
If $f=f(z)\colon \Sigma\longrightarrow \mathbb{E}^3$ is an oriented conformal immersion of constant mean curvature (CMC, for short) $H$ with a unit normal vector field $N$, then
\[
 \mathcal Q=Q(z)\,dz^2:=\langle f_{zz},N\rangle\,dz^2
\]
is a holomorphic quadratic differential called the {\it Hopf differential}. Zeros of $\mathcal{Q}$ are exactly umbilic points of $f$.  Since the sphere carries no nonzero holomorphic quadratic differential, the Hopf differential of a CMC sphere vanishes identically. This proves Hopf theorem.

On the other hand, the Hopf differential of a surface with boundary need no longer vanish even when the surface is a topological disc, but its interior zero still records the umbilic set. The above argument suggests a natural question for constant mean curvature surfaces with boundary: what boundary geometry reflects this interior holomorphic data?

For surfaces with boundary, Nitsche \cite{Nitsche} proved that a CMC disc in a Euclidean ball meeting the boundary sphere at a constant angle
is necessarily totally umbilic.  By the Joachimsthal theorem \cite{Joachimsthal}, since the sphere is totally umbilic, the boundary curve is a line of curvature of the CMC surface.
Since curvature lines are characterized as curves along which the geodesic torsion $\tau_g$ vanishes, the problem is naturally clarified by using the Darboux frame. 
Let $\gamma=\gamma(s)$ be a regular boundary component, parametrised by arclength $s$, and
write
\[
 (T,B,N),\qquad B=N\times T,
\]
for the Darboux frame, where $T$ is the positively oriented unit tangent and $N$ is the unit normal vector field of the surface. 
Its structure equations are
\begin{equation}\label{eq:Darboux-frame-intro}
 \frac{dT}{ds}=\kappa_gB+\kappa_nN,
 \qquad
 \frac{dB}{ds}=-\kappa_gT+\tau_gN,
 \qquad
 \frac{dN}{ds}=-\kappa_nT-\tau_gB.
\end{equation}
Here $\kappa_n$ and $\tau_g$ denote the normal curvature and the geodesic torsion of $\gamma$ in the surface.  If $z$ is any conformal coordinate
along the boundary, then 
\begin{equation}\label{eq:boundary-Hopf-intro}
 (\kappa_n-H)-i\tau_g
 =2Q(z(s))\left(\frac{dz}{ds}\right)^2.
\end{equation}
Thus the complex-valued function
\begin{equation}\label{eq:Phi-intro}
 \Phi_\gamma:=(\kappa_n-H)-i\tau_g
\end{equation}
is precisely the boundary expression of the Hopf differential $\mathcal{Q}$, in the moving tangent frame of $\gamma$.  Its real part measures the deviation of the normal curvature from the mean curvature, while its imaginary part measures the failure of the boundary tangent to be a principal direction.
Formula \eqref{eq:boundary-Hopf-intro} is the point of departure of the present work.  Brander and L\'opez \cite{BL} used the same boundary expression to derive integral identities for CMC discs, including a weighted mean formula for $H$ and criteria for total umbilicity.  

In this paper, we first establish in Section 2 the following index formula, which counts the zeros of $\kappa_n-H$ and $\tau_g$ along the boundary curve of a CMC surface. 
We set
\begin{equation}\label{eq:orderQ}
I:=\sum_{p\in\Sigma}\mathrm{ord}_p(Q),
\end{equation}
namely, the total order of the interior zeros of $Q$.

\begin{theorem}\label{thm:IF}%[Index formula for a punctured CMC disc]\label{thm:IF}
Let $f\colon \Sigma\to\mathbb{E}^3$ be a conformal CMC $H$ immersion, where $\Sigma$ is a disc with $g$ holes.
Assume that $\partial\Sigma$ has no umbilics and $f$ is regular on a neighborhood of $\Sigma$.
Then 
\[
 \#\{z\in\partial \Sigma\mid \kappa_n(z)=H\}\ge 2\,|I+2\chi(\Sigma)|,
\qquad
 \#\{z\in\partial \Sigma\mid \tau_g(z)=0\}\ge 2\,|I+2\chi(\Sigma)|.
\]
\end{theorem}
\noindent Here, $\chi(\Sigma)$ is the Euler characteristic of $\Sigma$ and $\chi(\Sigma)=1-g$ holds.
\vspace{0.1cm}

We also show in Section~\ref{subsec:branched} that Theorem~\ref{thm:IF} extends to branched CMC surfaces and to surfaces with finitely many punctures across which the Hopf differential extends meromorphically.

By Theorem \ref{thm:IF}, we obtain the following four vertex-like theorem for CMC discs.

\begin{corollary}\label{cor:vertexthm}
As in the setting of Theorem \ref{thm:IF}, when $g=0$, namely if $\Sigma$ is a disc,
\[
\#\{z\in\partial \Sigma\mid \kappa_n(z)=H\}\ge 2(I+2),
\qquad
 \#\{z\in\partial \Sigma\mid \tau_g(z)=0\}\ge 2(I+2).
\]
hold. In particular, both $\kappa_n-H$ and $\tau_g$ have at least four zeros.
\end{corollary}

In Sections 3 and 4, as an application of Theorem \ref{thm:IF} and Corollary \ref{cor:vertexthm}, we consider singularities of spacelike maximal surfaces.  It is well known that CMC $H$ surfaces in $\mathbb{E}^3$ are related to maximal surfaces in Lorentzian three-manifolds, through the following Calabi-type correspondences depending the value of $H$.
\begin{itemize}
\item[(1)]
When $H=0$, minimal surfaces in $\mathbb E^3$ correspond to maximal surfaces in the Lorentz--Minkowski space $\mathbb L^3$ through the Calabi correspondence; see \cite{Calabi}.
\item[(2)]
When $H\neq0$, CMC $H$ surfaces in $\mathbb E^3$ correspond to maximal surfaces in the Lorentzian Heisenberg group through the twin correspondence; see \cite{Lee} and \cite{Daniel}.
\end{itemize}

Here, a {\it maximal surface} is a spacelike surface of zero mean curvature in the corresponding Lorentzian ambient space.  In contrast with minimal surfaces in $\mathbb{E}^3$,  maximal surfaces naturally admit s{\it ingular points}, namely points where the surface is not an immersion. Maximal surfaces with singularities in $\mathbb L^3$ have been studied by several authors, beginning with the work of Estudillo and Romero \cite{ER}, and Umehara and Yamada \cite{UY}, while the corresponding singularity theory for maximal surfaces in the Lorentzian Heisenberg group was developed by Brander and Kobayashi \cite{BK}.

We here explain how Corollary \ref{cor:vertexthm} applies to case (1). Let  $(g,\omega)$ be the pair of meromorphic function $g$ and a holomorphic $1$-form $\omega$ on a disc $\Sigma\subset \mathbb{C}$. The Calabi correspondence is obtained by associating a minimal surface $f_E$ in $\mathbb{E}^3$ with a maximal surface $f_L$ in $\mathbb{L}^3$ as follows. Here, the Lorentzian metric on $\mathbb{L}^3$ has signature $(++-)$:%The Calabi correspondence is given by the relation between the following minimal surface $f_E$ in $\mathbb{E}^3$ and maximal surface $f_L$ in $\mathbb{L}^3$:
\begin{equation}%\label{eq:Calabi-minimal-intro}
f_E = \Re \int (1+g^2, i(1-g^2), -2ig) \omega,\quad 
 f_L = \Re \int (1+g^2, i(1-g^2),-2g)\omega
\end{equation}

The induced metrics of $f_E$ and $f_L$ are
\[
 ds_E^2=\left(1+|g|^2\right)^2|\omega|^2,\quad  ds_L^2=(1-|g|^2)^2|\omega|^2.
\]
 When $ds_E^2$ gives a positive definite metric and $ds_L^2$ does not vanish identically, the surface $f_L$ is called a {\it maxface} introduced in \cite{UY}.  By definition,  the set of singular points of a maxface $f_L$ is characterized by $|g|=1$. 

On the minimal surface side, $g$ represents the Gauss map of $f_E$ by stereographic projection, and hence the same condition $|g|=1$ means that the Gauss map of $f_E$ takes values in the equator of $\mathbb{S}^2$. Along such a curve $\gamma$ in $\Sigma$, the condition $g_z\neq 0$
means that $f_E$ has no umbilic points on $\gamma$.  We call the corresponding singular points of $f_L$ {\it non-degenerate}.

%%%%%%%%
To state our application, we briefly recall the terminology for singular points.  We regard $\mathbb{L}^3$ as $\mathbb{R}^3$ and use the Euclidean inner product $\langle, \rangle_E$ only for the following definition. A smooth map $f\colon \Sigma \to\mathbb{R}^3$ is called a {\it frontal} if there exists a smooth vector field $n\colon \Sigma\to\mathbb{S}^2$ such that $\langle df,n\rangle_E=0$. 
A frontal is called a {\it front} at $p\in \Sigma$ if $(f,n)\colon \Sigma \longrightarrow \mathbb{R}^3\times\mathbb{S}^2$ is an immersion at $p$.
Recall also that a maxface is always a frontal. Cuspidal edges and swallowtails are front singularities, whereas a cuspidal cross-cap is a typical singularity at which the maxface is not a front \cite{FSUY}.

%%%%%%%%

Combining the singularity criteria in Theorem \ref{thm:DarbouxInv}, which are expressed in terms of the Darboux-frame invariants, with Corollary \ref{cor:vertexthm}, we obtain the following.

\begin{theorem}\label{thm:maxface}
Let $f_L\colon M\to\mathbb{L}^3$ be a maxface, and suppose that a closed curve $\gamma\subset M$ consisting of non-degenerate singular points.  If $\gamma$ bounds a disc $\Sigma\subset M$, then, along $\gamma$,
\begin{itemize}
\item[(1)]
$f_L$ has at least $2(I+2)$ front singular points which are not
cuspidal edges, and
\item[(2)]
$f_L$ has at least $2(I+2)$ singular points at which $f_L$ is not
a front,
\end{itemize}
where
\[
  I
  =
  \sum_{p\in\operatorname{int}\Sigma}
  \operatorname{ord}_p Q_L
\]
is the total order of the interior zeros of the Hopf differential
$Q_L$ of $f_L$.  In particular, each of the two classes of singular
points above contains at least four points.
\end{theorem}

In Section~4, we finally establish an analogous result for singularities of
maximal surfaces in the Heisenberg group. See Corollary \ref{cor:vertex_maxface2}.

%%%%%%%%%%%

%%%%%%%%%
\section{Index formula for curves on CMC surfaces}
Let us denote Euclidean $3$-space with the standard metric $\langle \ ,\ \rangle$ by $\mathbb{E}^3$.
Let $f:\Sigma \subset \mathbb{C}\to\mathbb{E}^3$ be a conformal immersion whose first fundamental form is
\[
ds^2=e^{2\omega}|dz|^2,\quad z=s+it\in \Sigma
\]
and with a unit normal vector field $N$. The mean curvature $H$ and the Hopf differential $Qdz^2$ of $f$ are given by
\[
H=\frac{1}{2e^{2\omega}}\langle f_{z\bar{z}},N\rangle,\quad Qdz^2=\langle f_{zz},N\rangle dz^2 .
\]
The Codazzi equation implies that $Qdz^2$ is holomorphic on $\Sigma$ if and only if $H$ is constant. 
Since zeros of $Q$ coincide with umbilic points of the surface, each constant mean curvature $H$ (CMC $H$, for short) surface $f$ has isolated umbilic  points whenever it is not totally umbilic.

\subsection{Darboux invariants along a curve}

Let $\gamma\subset\Sigma$ be a regular curve parametrized by arclength $s$.
The Darboux frame $(T,B,N)$ along $\gamma$ is defined by
\[
T:=\gamma'_E(s),\qquad B:=N\times T,\quad \text{where $\gamma_E:=f\circ \gamma$},
\]
and the Darboux formulas are given as follows.
\begin{equation}\label{eq:Darboux}
T' = \kappa_g B + \kappa_n N,\quad 
B' = -\kappa_g T + \tau_g N,\quad
N' = -\kappa_n T - \tau_g B ,
\end{equation}
where $\kappa_g$, $\kappa_n$, and $\tau_g$ denote the geodesic curvature,
normal curvature, and geodesic torsion of $\gamma$. 
As pointed out in Brander--L\'opez \cite{BL}, the Hopf differential and Darboux invariants have the following relation.
\begin{lemma}\label{lemma:Q}
Along $\gamma=\gamma(s)$ the Hopf differential $Qdz^2$ satisfies
\[
2Q\left(\frac{dz}{ds}\right)^{2}=(\kappa_n-H-i\tau_g).
\]
\end{lemma}

\begin{proof}

Here, we give a sketch  of the proof assuming that $z=s+it$ is a conformal coordinate such that $\gamma$ is given by $t=0$. Hence, we give a proof for the case ${dz}/{ds}=1$.
By \eqref{eq:Darboux}, the shape operator $S:=-dN$ of $f$ satisfies the relations:
\[
S(T)=\kappa_n T+\tau_g B,\quad S(B)=\tau_g T+(2H-\kappa_n)B
\]
along $\gamma $. Hence, 
\begin{align*}
4Q=4\langle f_{zz},N \rangle &=\langle f_{ss}-f_{tt}-2if_{st},N \rangle\\
&=\left[\kappa_n-(2H-\kappa_n)-2i\tau_g\right]\\%&=\left[\kappa_n-(2H-\kappa_n)-2i\tau_g\right](d\gamma/ds)^2 \\
&=2(\kappa_n-H-i\tau_g).
\end{align*}

\end{proof}

Let us define the complex-valued function
\begin{equation}\label{eq:Phi}
\Phi(s):=\kappa_n^H(s)-i\tau_g(s),\quad \text{where $\kappa_n^H:=\kappa_n-H$}
\end{equation}
along $\gamma$. Then Lemma \ref{lemma:Q} implies that $\Phi(s)=0$ whenever $\gamma(s)$ is an umbilic point of $f$.

\subsection{An index formula on CMC surfaces}
From now on, we assume that the conformal immersion $f\colon \Sigma \subset \mathbb{C}\to\mathbb{E}^3$ has a constant mean curvature $H$ on a disc $\Sigma$ with $g$ holes (i.e., $\Sigma$ is a disc with $g$ interior discs removed). 
Throughout this paper, we assume that an immersion $f$ extends smoothly to an open neighborhood of the closure. In particular, $f$ admits a smooth immersion $\hat f:\hat{\Sigma}\to\mathbb{E}^3$ extending $f$ to the boundary.

In this section, we first prove Theorem \ref{thm:IF}.

%%%%%%%%%%

\begin{proof}[Proof of Theorem \ref{thm:IF}]
Choose a conformal coordinate $z$ on $\Sigma$ identifying it with a bounded planar
domain $\Omega\subset\mathbb{C}$, and orient each boundary component as the boundary
of $\Omega$, so that $\Omega$ lies on the left-hand side. The boundary $\partial\Sigma$ is decomposed into $b:=g+1$ boundary components $\gamma_j$ ($j=1,2,\cdots b$) such that $\partial\Sigma=\gamma_1\cup \gamma_2\cup \cdots \cup \gamma_{b}$.

By Lemma \ref{lemma:Q}, along each boundary component $\gamma_j\subset\partial\Sigma$ parametrized by arclength $s$,
one has
\begin{equation}\label{eq:winding1}
\Phi=2Q\left(\frac{dz}{ds}\right)^{2}.
\end{equation}
Since $\Phi$ and $Q$ does not have zeros along $\gamma$, we can consider the winding numbers $n_{\gamma_j}(\Phi)$ and $n_{\gamma_j}(Q)$ along the closed curve $\gamma_j$ defined by
\[
n_{\gamma_j}(\Phi):=\frac{1}{2\pi i}\int_{\gamma_j}\frac{d\Phi}{\Phi},\quad n_{\gamma_j}(Q):=\frac{1}{2\pi i}\int_{\gamma_j}\frac{dQ}{Q}.
\]

 By \eqref{eq:winding1}, they are related by 
\begin{equation}\label{eq:winding2}
n_{\gamma_j}(\Phi)
=
 n_{\gamma_j}(Q)
+
2n_{\gamma_j}\!\left(\frac{dz}{ds}\right).
\end{equation}

The contribution of a single boundary component $\gamma_j$ is
\[
n_{\gamma_j}\!\left(\frac{dz}{ds}\right)
=
\begin{cases}
1 & \text{if }\gamma_j\text{ is the outer boundary},\\
-1 & \text{if }\gamma_j\text{ is an inner boundary}.
\end{cases}
\]

Hence, the contribution of the whole boundary is
\begin{equation}\label{eq:winding3}
n_{\partial\Sigma}\!\left(\frac{dz}{ds}\right)
=1+g\times (-1)
=
\chi(\Sigma).
\end{equation}

On the other hand, summing over all boundary components and using the argument principle, we obtain
\begin{equation}\label{eq:winding4}
\sum_{j=1}^b{n_{\gamma_j}}(Q)=I.
\end{equation}

By using \eqref{eq:winding2}, \eqref{eq:winding3} and \eqref{eq:winding4}, we obtain
\[
\sum_{j=1}^bn_{\gamma_j}(\Phi)=I+2\chi(\Sigma).
\]

Now let $n_j:=n_{\gamma_j}(\Phi)$.
Since $\Phi$ is nowhere zero on $\partial\Sigma$, the real and imaginary parts of $\Phi$ have at least $2|n_j|$ zeros on $\gamma_j$.
Summing over all boundary components gives
\[
\#\{z\in\partial \Sigma\mid \kappa_n^H(z)=0\}\ge 2\sum_{j=1}^b|n_j|
\ge 2\left|\sum_{j=1}^bn_j\right|=2|I+2\chi(\Sigma)|.
\]
The same argument yields
\[
\#\{z\in\partial \Sigma\mid \tau_g(z)=0\}\ge 2\,|I+2\chi(\Sigma)|.
\]
This proves the theorem.
\end{proof}

%%%%%%%%
\subsection{Extension to branched CMC surfaces and meromorphic Hopf differentials}\label{subsec:branched}

Theorem~\ref{thm:IF} extends without essential change to branched CMC surfaces and to surfaces with finitely many punctures across which the Hopf differential extends meromorphically.  Such punctures may, for example, represent ends of minimal surfaces.

More precisely, let $\Sigma$ be a disc with $g$ holes, and let
\[
P=\{p_1,\ldots,p_r\}\subset\operatorname{int}\Sigma
\]
be a finite set. Suppose that
\[
f\colon\Sigma\setminus P\longrightarrow\mathbb E^3
\]
is a smooth branched conformal CMC $H$ surface in the sense of \cite{DHS}.
Isolated points where $df={\bf 0}$ are called {\it branch points} and the unit normal vector field $N$ of $f$ extends smoothly across branch points, see \cite[$\S 5.1$]{DHS}.  Hence, the relation
\[
Qdz^2=\langle f_{zz},N\rangle dz^2 =-\langle f_{z},N_{z}\rangle dz^2 
\]
implies that the Hopf differential is well-defined also at branch points and vanishes there.

Assume that $f$ is regular on a neighborhood of $\partial\Sigma$, and that its Hopf differential $Qdz^2$ extends meromorphically to $\Sigma$ and has no zeros and poles on $\partial\Sigma$.

For $p\in\operatorname{int}\Sigma$ we write 
\[
\ord_pQ=
\begin{cases}
m, & \text{if $p$ is a zero of $Q$ of order $m$},\\[1mm]
0, & \text{if $Q$ is holomorphic and nonzero at $p$},\\[1mm]
-m, & \text{if $p$ is a pole of $Q$ of order $m$}.
\end{cases}
\]

Set
\[
I:=\sum_{p\in\operatorname{int}\Sigma}\ord_pQ,
\]
Then the same proof as that of Theorem~\ref{thm:IF}, with the argument principle applied to the meromorphic quadratic differential $Qdz^2$,
 gives the same estimate:
 
 \begin{proposition}\label{prop:IF_branched}%[Index formula for a punctured CMC disc]\label{thm:IF}
Let $f\colon \Sigma\setminus P\longrightarrow\mathbb E^3$ be a conformal branched CMC $H$ surface, where $\Sigma$ is a disc with $g$ holes and $P\subset \operatorname{int}\Sigma$ be a finite set.
Assume that $f$ is regular on a neighborhood of $\partial\Sigma$, and that its Hopf differential $Qdz^2$ extends meromorphically to $\Sigma$ and has no zeros and poles on $\partial\Sigma$. Then 
\[
 \#\{z\in\partial \Sigma\mid \kappa_n(z)=H\}\ge 2\,|I+2\chi(\Sigma)|,
\qquad
 \#\{z\in\partial \Sigma\mid \tau_g(z)=0\}\ge 2\,|I+2\chi(\Sigma)|.
\]
 \end{proposition}

See Example \ref{ex:branched} for examples of surfaces with such branch points and poles of $Q$.

%%%%%%%%%%
%%%%%%%%%%

\section{Equatorial curve on minimal surfaces and its application}

Let $(x_1,x_2,x_3)$ be the standard coordinates of $\mathbb{E}^3$ and $e_3=(0,0,1)$.

\begin{definition}
Let $f\colon \Sigma\to\mathbb{E}^3$ be a conformal CMC $H$ immersion. 
A curve $\gamma\subset\Sigma$ is called an {\it equatorial curve} if there exists a unit vector $e$ in $\mathbb{E}^3$ such that $\langle N,e \rangle=0$
holds along $\gamma$. 
Moreover, an equatorial curve $\gamma$ is called {\it non-degenerate} if there is no umbilic point along $\gamma$ and no point satisfying $(\kappa_n,\tau_g)= (0,0)$.
\end{definition}

Under a suitable isometry, we may assume without loss of generality that $e=e_3$. In this paper, whenever we refer to an equatorial curve $\gamma_E $, we always mean one with respect to $e=e_3$; that is, a curve satisfying
\begin{equation}\label{eq:equatorial}
N_3=\langle N,e_3 \rangle=0 \quad \text{along \( \gamma_E \).}
\end{equation}

The notion of equatorial curves was introduced by Brander and Kobayashi \cite{BK} to study singularities on maximal surfaces in the Lorentzian Heisenberg $3$-space $\mathrm{Nil}_3$. 
Moreover, the notion of an equatorial curve has also been effectively employed in the study of singularities on timelike minimal surfaces in $\mathrm{Nil}_3$ furnished with a left invariant Lorentzian metric, see \cite{AK1, AK2}.

In this section, we show that singularities of maximal surfaces in Minkowski space $\mathbb{L}^3$ %and in $\mathrm{Nil}_3$%
can be characterized by using the Darboux invariants of equatorial curves in $\mathbb{E}^3$, and, as an application of the index formula in the previous section, we estimate the number of singularities with prescribed diffeomorphism types.

As is well known that any minimal surface $f_E$ in $\mathbb{E}^3$ can be locally represented by the Weierstrass--Enneper representation formula \cite{En, Wei}:
\begin{equation}\label{eq:WeierstrassEnneper}
f_E(z) = \Re \int^z (1+g^2, i(1-g^2), -2ig) \omega
\end{equation}
for some meromorphic function $g$ and holomorphic $1$-form $\omega$ such that $g^2 \omega$ is also holomorphic. The pair $(g,\omega)$ is called the {\it Weierstrass data} of $f$. Here, $g$ is the stereographic projection of the Gauss map of $f$ into the complex plane.

The same data $(g, \omega)$ induces a maximal surface in Lorentz-Minkowski $3$-space $\mathbb{L}^3$ with signature $(++-)$,
\begin{equation}\label{eq:WeierstrassL3}
f_L(z) = \Re \int^z (1+g^2, i(1-g^2),-2g)\omega
\end{equation}
which is introduced by Kobayashi \cite{Kobayashi}. 
In general the surface $f_L$ may have a {\it singular point}, at which $f_L$ is not immersed and the following notion of maximal surfaces with singular points was introduced by Umehara--Yamada \cite{UY}:

\begin{definition}[\cite{UY}]\label{def:maxface1}
Let $g$ and $\omega$ be a meromorphic function and a holomorphic $1$-form on a Riemann surface $\Sigma$ such that 
\begin{itemize}
\item $ds_E^2=\left( 1+|g|^2\right)^2|\omega|^2$ gives a positive definite metric, and 
\item $ds_L^2=\left( 1-|g|^2\right)^2|\omega|^2$ does not vanish identically.
\end{itemize}
If 
\[
\Re \oint_c (1+g^2, i(1-g^2), -2g) \omega={\bm 0}
\]
for any loop $c$ on $\Sigma$, the surface $f_L$ in \eqref{eq:WeierstrassL3} is called a {\it maxface}.
\end{definition}
We call the minimal surface $f_E$ corresponding to a maxface $f_L$ via \eqref{eq:WeierstrassEnneper} the {\it dual minimal surface}. The metrics $ds_E^2$ and $ds_L^2$ are those of $f_E$ and $f_L$, respectively.
By definition, the set of singular points of $f_L$ is given $\{z\in \Sigma \mid |g|=1\}$. 
On the other hand, the positively oriented unit normal vector field $N_E$ of the dual minimal surface $f_E$ is given
\begin{equation}\label{eq:normal}
N_E=\frac{1}{1+|g|^2}(2\Im{(g)},-2\Re{(g)}, |g|^2-1),%\frac{1}{1+|g|^2}(i(g-\bar{g}),g+\bar{g}, 1-|g|^2),
\end{equation}
and $\langle N_E, e_3 \rangle =\frac{|g|^2-1}{|g|^2+1}$. Therefore, singular points of a maxface $f_L$ in $\mathbb{L}^3$ are characterized by the unit normal vector field $N_E$ of the dual minimal surface $f_E$:

\begin{lemma}\label{lemma:criteria1}
Let $z\in \Sigma$ be a point of a maxface $f_L\colon \Sigma \to \mathbb{L}^3$ in \eqref{eq:WeierstrassL3}, and $N_E$ be the unit normal vector field of the dual minimal surface $f_E$. The following statements hold.
\begin{itemize}
\item[(1)] $z$ is a singular point of $f_L$ if and only if $\langle N_E(z), e_3\rangle =0$,
\item[(2)]  $z$ is a non-degenerate singular point of $f_L$ if and only if $\langle N_E(z), e_3\rangle =0$ and $\langle (dN_E)_z, e_3\rangle \neq 0$.
\end{itemize}
\end{lemma}
Here, we recall basic notions of singular points , including non-degeneracy as above. 
%Singular points of a smooth map $f$, at which $f$ is not immersed are characterized as zeros of the function $\lambda$ defined by
%\[
%f_s\times f_t =\lambda n,\quad z=s+it \in \Sigma
%\] 
%A singular point $z$ of $f$ is said to be {\it non-degenerate} if $d\lambda_z\neq {\bm 0}$.
A smooth map $f\colon \Sigma \subset \mathbb{C} \longrightarrow N^3$ from $\Sigma$ into a Riemannian $3$-manifold $(N^3,g)$ is called a {\it frontal} if there exists a unit vector field $n$ along $f$ such that $g(df,n)=0$. If the map $L:=(f,n)$ is an immersion, $f$ is called a {\it front}. 
A point $z\in \Sigma$ at which a frontal $f$ is not an immersion is called a {\it singular point} of $f$, and we call the set of singular points of $f$ the {\it singular set}. 
Let $\Omega$ be the volume element of $(N^3,g)$. %The function $\lambda$ on $(U;u,v)$ is called the {\it signed area density function} of the frontal $f$. 
Singular points are characterized as zeros of the function $\lambda:=\Omega(f_s, f_t, n)$, where $z=s+it$. Moreover, a singular point $z$ is called {\it non-degenerate} if $d\lambda_z \neq{\bm 0}$. 

By Lemma \ref{lemma:criteria1}, the singular curve $\gamma\subset \Sigma$ of $f_L$ which consists of non-degenerate singular points induces a regular equatorial curve $\gamma_E:=f_E\circ \gamma$ on the dual minimal surface $f_E$. 
From now on, let us see specific diffeomorphism types of singular points.

Let $\Sigma_i$ be domains of $\mathbb{R}^2$ and $z_i$ be points in $\Sigma_i$ ($i=1, 2$). Two smooth map germs $f_1\colon (\Sigma_1,z_1)\longrightarrow (N^3,f_1(z_1))$ and $f_2 \colon (\Sigma_2,z_2)\longrightarrow (N^3,f_2(z_2))$ are {\it $\mathcal{A}$-equivalent} if there exist diffeomorphism germs $\Phi\colon (\mathbb{R}^2,z_1) \longrightarrow (\mathbb{R}^2,z_2)$ and $\Psi\colon (N^3,f_1(z_1)) \longrightarrow (N^3,f_2(z_2))$ such that $f_2 = \Psi \circ f_1\circ \Phi^{-1}$. As typical singular points, a {\it cuspidal edge}, a {\it swallowtail} and a {\it cuspidal cross cap} are given as singularities which are $\mathcal{A}$-equivalent to 
\[
f_{CE}(s,t) =(s,t^2,t^3),\quad f_{SW}(s,t)=(3s^4+s^2t,4s^3+2st,t),\quad f_{CCR}(s,t)=(s,t^2,st^3)
\]
at origin, respectively. Cuspidal edges and swallowtails are singular points of fronts, and cuspidal cross caps are singular points of frontals but not fronts.

By exactly the same argument as in \cite[Theorem $4.10$]{AK1} which characterizes several types of singularities on timelike minimal surfaces in the Lorentzian Heisenberg $3$-space, we can easily prove that types of singular points of $f_L$ are characterized by using $\gamma_E$ as follows.

\begin{lemma}\label{lemma:criteria2}
Let $z$ be a non-degenerate singular point of a maxface $f_L$ in \eqref{eq:WeierstrassL3} and $\gamma_E$ be the equatorial curve of the corresponding minimal surface $f$ in \eqref{eq:WeierstrassEnneper}. Then the following statements hold.
\begin{enumerate}
\item $f_L$ is a front at $z$ if and only if $\inner{{\gamma_E}'}{e_3} \neq 0$ at $z$,
\item $f_L$ is $\mathcal{A}$-equivalent to the cuspidal edge at $z$ if and only if
\[
\inner{{\gamma_E}'}{e_3} \neq 0
\quad \text{and} \quad
{\gamma_E}' \nparallel e_3
\quad \text{at $z$},
\]
\item $f_L$ is $\mathcal{A}$-equivalent to the swallowtail at $z$ if and only if
\[
\inner{{\gamma_E}'}{e_3} \neq 0,
\quad
{\gamma_E}' \parallel e_3,
\quad \text{and} \quad
{\gamma_E}'' \nparallel e_3
\quad \text{at $z$},
\]
\item $f_L$ is $\mathcal{A}$-equivalent to the cuspidal cross cap at $z$ if and only if
\[
\inner{{\gamma_E}'}{e_3} = 0,
\quad
{\gamma_E}' \nparallel e_3,
\quad \text{and} \quad
\inner{{\gamma_E}''}{e_3} \neq 0
\quad \text{at $z$}.
\]
\end{enumerate}
\end{lemma}
Here, we remark that the above criteria do not depend on parametrizations of $\gamma_E$.

\begin{proof}
Here, we give only a sketch of the proof. Since the singular set of $f_L$ is $\{z\in \Sigma \mid |g|=1\}$, along a singular curve $\gamma=\gamma(s)$, the relation $g(\gamma)\overline{g(\gamma)}=1$ holds. By taking the derivative of this relation with respect to $s$, we can reparameterize $\gamma$ so that 
\begin{equation}\label{eq:singularcurve}
\gamma' = i\overline{\left( \frac{g_z}{g}\right)}\quad \text{along $\gamma$},
\end{equation}
where $'$ means the derivative with respect to the parameter of $\gamma$.
By using \eqref{eq:WeierstrassL3} and \eqref{eq:singularcurve}, we can check that the equatorial curve $\gamma_E:=f_E\circ \gamma$ has the tangential vector field 
\[
\gamma_E'=2|\hat{\omega}|^2\left(\Re{(g)}\Im{\left(\frac{g_z}{g^2\hat{\omega}}\right)}, \Im{(g)}\Im{\left(\frac{g_z}{g^2\hat{\omega}}\right)},  \Re{\left(\frac{g_z}{g^2\hat{\omega}}\right)}\right).
\]
In particular, $\inner{{\gamma_E}'}{e_3} = 0$ if and only if $\Re{\left(\frac{g_z}{g^2\hat{\omega}}\right)} \neq 0$, and ${\gamma_E}' \parallel e_3$ if and only if $\Im{\left(\frac{g_z}{g^2\hat{\omega}}\right)} \neq 0$. By using the criteria in \cite[Theorem 3.1 and Lemma 3.3]{UY} and \cite[Theorem 2.4]{FSUY}, we obtain desired results.
\end{proof}

By Lemma \ref{lemma:criteria2}, types of singular points of each maxface $f_L$ can be characterized by the invariants $\kappa_g$, $\kappa_n$, and $\tau_g$ of the Darboux frame of the equatorial curve $\gamma_E$ on $f_E$ as follows.

\begin{theorem}\label{thm:DarbouxInv}
Under the same setting of Lemma $\ref{lemma:criteria2}$, let us assume that the equatorial curve $\gamma_E$ of $f_E$ in \eqref{eq:WeierstrassEnneper} is non-degenerate. Then the following statements hold.
\begin{enumerate}
\item $f_L$ is a front at $z$ if and only if $\tau_g \neq 0$ at $z$,
\item $f_L$ is $\mathcal{A}$-equivalent to the cuspidal edge at $z$ if and only if $\tau_g \neq 0$ and $\kappa_n \neq 0$ at $z$,%
\item $f_L$ is $\mathcal{A}$-equivalent to the swallowtail at $z$ if and only if $\tau_g \neq 0$, $\kappa_n = 0$ and $\kappa_g \neq 0$ at $z$
\item $f_L$ is $\mathcal{A}$-equivalent to the cuspidal cross cap at $z$ if and only if $\tau_g = 0$, $\kappa_n \neq 0$ and $\kappa_g \neq 0$ at $z$.
\end{enumerate}
\end{theorem}

\begin{proof}
For a non-degenerate equatorial curve $\gamma$, by taking the derivative of the equatorial condition \eqref{eq:equatorial} and using the Darboux equations \eqref{eq:Darboux}, we have the relations along $\gamma_E$
\begin{equation}\label{eq:basic-rel}
\kappa_n T_3 + \tau_g B_3 = 0,
\qquad
T_3^2 + B_3^2 = 1,
\end{equation}
where $T=(T_1,T_2,T_3)$ and $B=(B_1,B_2,B_3)$.
Moreover, one has
\begin{equation}\label{eq:psi-frame}
(T_3,B_3)
=
\pm \frac{(-\tau_g,\kappa_n)}{\sqrt{\kappa_n^2+\tau_g^2}}.
\end{equation}
In particular, this with the condition \eqref{eq:equatorial} implies that
\begin{equation}\label{eq:zeros}
{\gamma_E}'(s) \parallel e_3 \iff B_3(s) = 0 \iff \kappa_n(s)= 0,
\qquad
\inner{{\gamma_E}'(s)}{e_3} = T_3(s) = 0 \iff \tau_g(s)= 0.
\end{equation}
%Moreover, since $N_3=0$ along $\gamma$, $B_3(s)=0$ is equivalent to $T(s)\parallel e_3$, that is, $T(s)$ is parallel to $e_3$.
By Lemma \ref{lemma:criteria2}, we have proved the assertions (i) and (ii). 

Next, we prove (iii). The conditions $\inner{{\gamma_E}'}{e_3} \neq 0$ and ${\gamma_E}' \parallel e_3$ of the swallowtail condition at $z=\gamma(s)$ in Lemma \ref{lemma:criteria2} are equivalent to $\tau_g\neq  0$ and $\kappa_n=0$ at $z$, respectively. Hence, under this assumption,
\[
\gamma_E''(s)=T'(s) = \kappa_g B + \kappa_n N
\]
is not parallel to $e_3$ is equivalent to $\kappa_g(s)\neq 0$ since $N(s) \parallel e_3$ and $B(s) \nparallel e_3$.
This proves the assertion (iii).

Finally, we can prove (iv) by using a similar argument of the above proof of the assertion (iii) and the relation $\langle \gamma_E''(s), e_3\rangle_E=\kappa_g(s) B_3(s)$.
\end{proof}

As an application of Theorem \ref{thm:DarbouxInv} and the four vertex-like theorem in Corollary \ref{cor:vertexthm}, we can count specific singular points as follows.
\begin{corollary}[Four vertex-like theorem on maxfaces in $\mathbb{L}^3$]\label{cor:vertex_maxface}
If a closed non-degenerate equatorial curve $\gamma_E=f_E\circ \gamma$ of a minimal surface $f_E$ in \eqref{eq:WeierstrassEnneper} bounds a disc $\Sigma$, then the corresponding maxface $f_L$ has the following properties along $\gamma$:
\begin{itemize}
\item[(1)] $f_L$ has at least $2(I+2)$ front singular points other than cuspidal edges, and 
\item[(2)] $f_L$ has at least $2(I+2)$ singular points at which $f_L$ is not a front, 
\end{itemize}
where $I$ is the total order of the interior zeros of the Hopf differential as in \eqref{eq:orderQ}. In particular, since $2(I+2)\geq 4$, $f_L$ has at least four such singular points along $\gamma$.
\end{corollary}

\begin{remark}%[Total geodesic curvature and total curvature]
Under the assumption of Corollary \ref{cor:vertex_maxface}, the number $2(I+2)$ is also written by the absolute total geodesic curvature as
\begin{equation}\label{eq:TGC}
I+2 =\left| \frac{1}{2\pi}\int_{\gamma_E} \kappa_g ds \right|.
\end{equation}
Indeed, by \eqref{eq:basic-rel}, we can write
$(T_3,B_3)=(\cos\theta,\sin\theta)$
for some smooth function \(\theta\) along $\gamma_E$. Differentiating
$e_3=\cos\theta\,T+\sin\theta\,B$ and using the Darboux equations, we obtain
$\theta'=-\kappa_g$.  Hence, a direct computation shows that the total change of $\theta$ coincides with $2\pi$ times the winding number of $\Phi=\kappa_n-i\tau_g$, which proves \eqref{eq:TGC}. In particular, $\left|\int_{\gamma_E} \kappa_g ds \right|\geq 4\pi$ holds and the equality holds if and only if the index $I=0$. 
\if0
Moreover, since $\kappa^2=\kappa_g^2+\kappa_n^2$, we have
$\kappa\ge |\kappa_g|$. Hence,
\[
\int_{\gamma_E}\kappa\,ds
\ge
\int_{\gamma_E}|\kappa_g|\,ds
\ge
\left|\int_{\gamma_E}\kappa_g\,ds\right|
=
2\pi(I+2)
\ge 4\pi,
\]
and equality would imply $\kappa_n\equiv0$ along $\gamma_E$.
However, an equatorial curve with $\kappa_n\equiv0$ is a vertical line,
and hence cannot be closed. Therefore,
\[
\int_{\gamma_E}\kappa\,ds>4\pi.
\]
\fi
\end{remark}

\begin{example}[Higher order Enneper surfaces]\label{ex:Enneper}.
For an integer $n\ge 1$, the minimal surface $f_E$ with Weierstrass data $(g,\omega)=(z^n,\frac{1}{2}dz)$ is called the {\it Enneper's minimal surface of order $n$}. Since $|g(z)|=1$ on $\gamma(s)=e^{is}$, $s\in [0,2\pi]$, the curve $\gamma_E=f_E\circ \gamma$ gives an equatorial curve of $f_E$ by Lemma \ref{lemma:criteria1}.

Let $\Sigma$ be the unit disc $\mathbb{D}\subset \mathbb{C}$ whose boundary $\partial{\Sigma}$ is parametrized by $\gamma$.
Since the induced metric of $f_E$ is
\[
ds_E^2=(1+|g|^2)^2|\omega|^2
=\frac{1}{4}(1+|z|^{2n})^2|dz|^2,
\]
$s$ is an arclength parameter of $\gamma$. In particular, we have the Darboux frame $\{T,B,N\}$ along $\gamma=\gamma(s)$ as  
\[
T(s)={\gamma_E}'(s), \quad B(s)=N(s)\times T(s),\quad N(s)=N_E(\gamma(s)).%\frac{\partial{f_E}}{\partial{s}}
\]
By a straightforward calculation shows that the Darboux invariants in \eqref{eq:Darboux} are 
\begin{equation}\label{eq:DarbouxInv_Enneper}
\kappa_g=n+1,\quad \kappa_n=n\sin{\left[(n+1)s\right]},\quad \tau_g=n\cos{\left[(n+1)s\right]}.
\end{equation}

On the other hand, the Hopf differential is
\[
Qdz^2=i\omega dg=\frac{1}{2}inz^{n-1}dz^2.
\]
Hence $Q$ has a zero of order $n-1$ at $z=0$, and then its index on $\Sigma$ is $I=n-1$. 
Therefore, we can see that $\kappa_n$ and $\tau_g$ have $2(n+1)=2(I+2\chi(\Sigma))$ zeros along $\gamma$, which gives sharpness of the index formula in Theorem \ref{thm:IF}.

Furthermore, the corresponding maxface $f_L$ has $2(n+1)$ swallowtails and $2(n+1)$ cuspidal cross caps along $\gamma$ by the equation \eqref{eq:DarbouxInv_Enneper} and Theorem \ref{thm:DarbouxInv}. This also gives sharpness of the estimation in Corollary \ref{cor:vertex_maxface}.
See Figure \ref{Fig:Enneper}. In particular, when $n=1$ the surface has $4$ swallowtails and cuspidal cross caps. 
\begin{figure}[h]
\vspace{-2.0cm}
\begin{center}
 \begin{tabular}{{c@{\hspace{-10mm}}c}}
\hspace{10mm}   \resizebox{8.0cm}{!}{\includegraphics[clip,scale=0.30,bb=0 0 555 449]{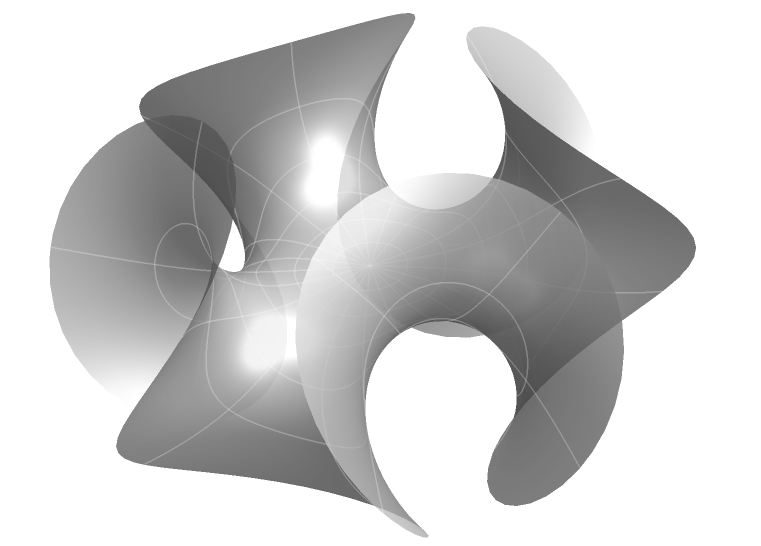}}&
 \hspace{-0mm} 
\resizebox{8.0cm}{!}{\includegraphics[clip,scale=0.30,bb=0 0 555 449]{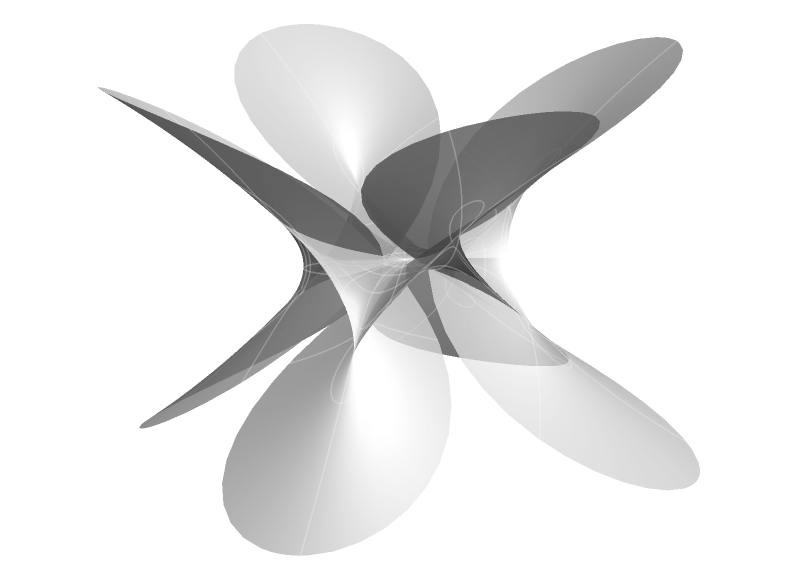}} 
 % {\hspace{-15mm}\footnotesize  timelike CMC $H=1$ B-scroll $f_L$ in $\mathbb{L}^3$} &
  %{\hspace{-35mm}\footnotesize  timelike minimal B-scroll type surface $f$ in $\Nil(1)$}
 \end{tabular}
 \caption{The Enneper's minimal surface in $\mathbb{E}^3$ with order $n=2$, which has index $I=1$ (left) and the corresponding maximal surface in $\mathbb{L}^3$, which has $6=2(I+2)$ swallowtails and cuspidal cross caps (right).}
 \label{Fig:Enneper}
\end{center}
\end{figure}

\end{example}

\begin{example}[Catenoid]\label{ex:catenoid}
The Weierstrass data $(g, \omega)=(z,\frac{i}{2z^2}dz)$ in \eqref{eq:WeierstrassEnneper} gives the catenoid
 \[
f_E(R, \theta)=\left(-\cosh{R}\sin{\theta},\cosh{R}\cos{\theta}, R\right),\quad z=e^{R+i\theta}.%f_E(r, \theta)=\left(-\cosh{(\log{r})}\sin{\theta},\cosh{(\log{r})}\cos{\theta}, \log{r}\right).
\]
Its neck circle %$\gamma_E(\theta):=f_E(0,\theta)$ $(0\leq \theta< 2\pi)$ 
\[
\gamma_E(\theta)=f_E(0,\theta)=\left(-\sin{\theta},\cos{\theta}, 0\right),
\qquad 0\leq \theta< 2\pi.
\]
is an non-degenerate equatorial curve with the arclength parameter.

If we consider the annular domain $\Sigma_\varepsilon=\{re^{i\theta}\in \mathbb{C}\mid 0\leq \theta < 2\pi, \varepsilon \leq r\leq 1\}$ for some $\varepsilon >0$, the Darboux invariants along each horizontal closed curve $\gamma(\theta):=f_E(R, \theta)$ for any fixed $R=\log{r}$ can be computed as
\[
\kappa_g=\frac{\sinh{R}}{\cosh^2{R}},\quad \kappa_n=\frac{1}{\cosh^2{R}},\quad \tau_g=0.
\]
Since $\kappa_n$ does not have zeros and $I=\chi(\Sigma_\varepsilon)=0$, this gives the lower bound of the estimation $Z_{\partial\Sigma}(\kappa_n)\geq 2\,|I+2\chi(\Sigma_\varepsilon)|=0$ in Theorem \ref{thm:IF}.
\end{example}

We saw in Example \ref{ex:catenoid} that the neck circle of the catenoid appears as a boundary component of annular domain with $\tau_g\equiv 0$ (that is, a curvature line). We can see that such a closed curve does not bound a CMC $H$ disc, except in the totally umbilic case.
In fact, let us assume that a boundary closed curve of a CMC $H$ disc has a constant ratio of the geodesic torsion $\tau_g$ to the curvature $\kappa_n^H$, that is, it satisfies the relation $a\tau_g+b\kappa_n^H\equiv 0$ along $\gamma_E$ for some $(a,b)\neq (0,0)$. Then the winding number of $\Phi$ in \eqref{eq:Phi} is zero, which contradicts to the estimations in Corollary \ref{cor:vertexthm}.
In summary, we obtain a similar restriction on the geometry of closed curves on CMC surfaces as discussed in \cite{BL}.

\begin{corollary}
There exists no conformal immersed CMC $H$ disc $f_E\colon \mathbb{D}\cup \partial{\mathbb{D}} \to\mathbb{E}^3$ such that it satisfies the relation $a\tau_g+b\kappa_n^H\equiv 0$ along $\gamma_E$ for some constants $(a,b)\neq (0,0)$ and the boundary curve $\gamma_E=f_E(\partial{\mathbb{D}})$ contains no umbilic points.
\end{corollary}

At the end of this section, we present an example illustrating that Theorem~\ref{thm:IF} remains valid for minimal surfaces with branch points and ends, as mentioned in Section~\ref{subsec:branched}.

\begin{example}\label{ex:branched}
Let us consider the minimal surface $f_E$ with Weierstrass data $(g,\omega)=\left(z^2,\frac{z^2-a^2}{z^2}dz\right)$ on the unit disc $\Sigma=\mathbb{D}$ for some $0<a<1$. 
By \eqref{eq:WeierstrassEnneper}, $z=\pm a$ are branch points of $f_E$, at which $df_E={\bf 0}$. The origin $o$ corresponds to an embedded planar end at which $f_E$ is asymptotic to a horizontal plane.

Since Hopf differential $Qdz^2$ is written as
\[
Qdz^2=i\omega dg=2i\frac{z^2-a^2}{z}dz^2,
\]
we have $\mathrm{ord}_o(Q)=-1$ and $\mathrm{ord}_{\pm a}(Q)=1$. Hence the index $I$ is $I=-1+1+1=1$.

Since $\chi(\Sigma)=1$, Proposition~\ref{prop:IF_branched} gives
\[
\#\{z\in\partial\mathbb D\mid \kappa_n(z)=0\}\ge6,
\qquad
\#\{z\in\partial\mathbb D\mid \tau_g(z)=0\}\ge6.
\]

In fact, these estimates are sharp. Along the equatorial curve $\partial\mathbb D$, writing $z=e^{it}$, the relevant real and imaginary parts of the Hopf differential are, up to nonzero constant factors,
\[
\cos 3t-a^2\cos t
\qquad\text{and}\qquad
\sin 3t-a^2\sin t,
\]
respectively. Since $0<a<1$, each of these functions has exactly six zeros on $[0,2\pi)$. Correspondingly, the dual maximal surface $f_L$ in \eqref{eq:WeierstrassL3} has six swallowtails and six cuspidal cross caps. Thus the lower bound in Proposition~\ref{prop:IF_branched} is attained. 
See Figure \ref{Fig:Branch}.

\begin{figure}[h]
\vspace{-2.0cm}
\begin{center}
 \begin{tabular}{{c@{\hspace{-10mm}}c}}
\hspace{10mm}   \resizebox{8.0cm}{!}{\includegraphics[clip,scale=0.30,bb=0 0 555 449]{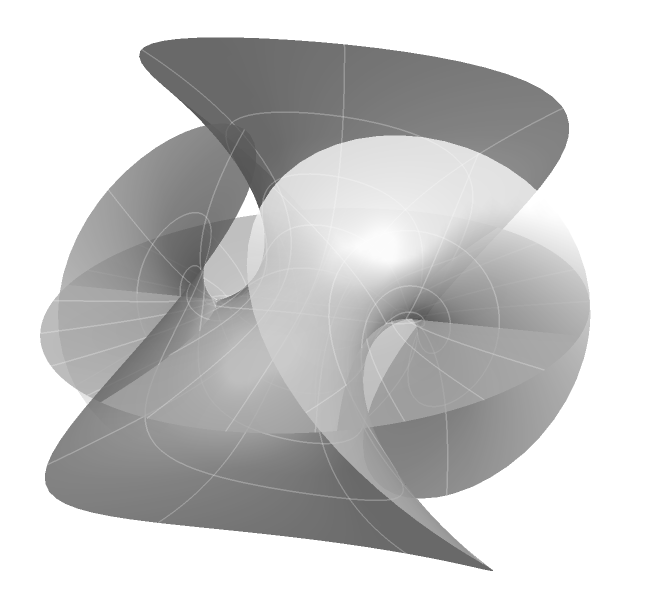}}&
 \hspace{-0mm} 
\resizebox{8.0cm}{!}{\includegraphics[clip,scale=0.30,bb=0 0 555 449]{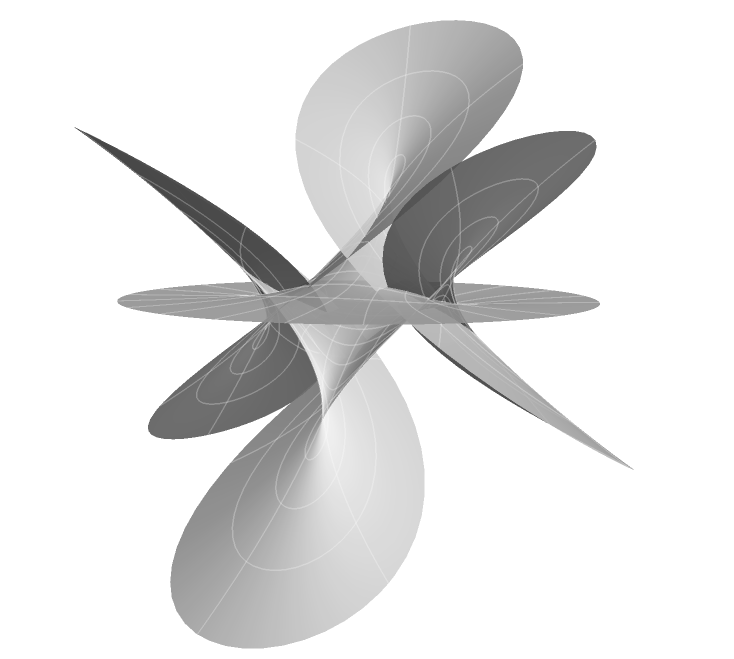}} 
 % {\hspace{-15mm}\footnotesize  timelike CMC $H=1$ B-scroll $f_L$ in $\mathbb{L}^3$} &
  %{\hspace{-35mm}\footnotesize  timelike minimal B-scroll type surface $f$ in $\Nil(1)$}
 \end{tabular}
 \caption{A minimal surface in $\mathbb{E}^3$ with branch points and a planar end (left) and the corresponding maximal surface in $\mathbb{L}^3$, which has $6=2(I+2)$ swallowtails and cuspidal cross caps (right).}
 \label{Fig:Branch}
\end{center}
\end{figure}

\end{example}

%%%%%%%%%%%%%%%%

\section{Equatorial curve on CMC surfaces and its application}

In the previous section, we discussed a correspondence between minimal surfaces in $\mathbb{E}^3$ and maximal surfaces in $\mathbb{L}^3$. In this section, we consider the analogous correspondence for constant mean curvature $H$ surfaces in $\mathbb{E}^3$.

Let $\tau$ be a non-zero constant in $\mathbb{R}$. The three-dimensional Heisenberg group $\Nil(\tau)$ is a standard model of nilpotent Lie groups, and is regarded as the Lie group $\mathbb{R}^3$ equipped with the following group multiplication$:$
\[
\begin{pmatrix}x^1\\ x^2\\ x^3\end{pmatrix} \cdot \begin{pmatrix}y^1\\ y^2\\ y^3\end{pmatrix} = \begin{pmatrix}x^1+y^1\\ x^2+y^2\\ x^3+y^3 +\tau (x^1y^2-x^2y^1)\end{pmatrix}.
\]
The Lie algebra, denoted by $\nil(\tau)$, corresponding to $\Nil(\tau)$ is $\mathbb{R}^3$ endowed with the bracket $[,]$ satisfying following relations.
\[
[e_1, e_2]=2\tau e_3,
\quad
[e_2, e_3]=0,
\quad
[e_3, e_1]=0,
\]
where $e_1={}^t(1,0,0)$, $e_2={}^t(0,1,0)$, and $e_3={}^t(0,0,1)$ form the standard basis of $\mathbb{R}^3$ and the center is obviously given by $e_3$.
The Heisenberg group $\Nil(\tau)$ admits a Riemannian left invariant metric $g_R$ that is compatible with the group structure$:$
\begin{equation}\label{eq: Riem met}
g_R = dx^1 \otimes dx^1 + dx^2 \otimes dx^2 + \eta(\tau) \otimes \eta(\tau),
\end{equation}
where $\eta(\tau) = dx^3 + \tau (x^2 dx^1-x^1 dx^2)$.

Although any left invariant Riemannian metric on $\Nil(\tau)$ is isometric with $g_R$, Rahmani \cite{Rahmani} showed that there exist three types of left invariant Lorentzian metrics on $\Nil(\tau)$, two non-flat metrics and one flat metric. They are classified according to whether the direction of the center $E_3=\partial/\partial{x_3}$ is spacelike, timelike, or lightlike. In particular, non-flat Lorentzian metrics are given as follows:
\begin{equation}\label{eq: lorentzian metric}
\begin{aligned}
g_+&= -dx^1 \otimes dx^1 + dx^2 \otimes dx^2 + \eta(\tau) \otimes \eta(\tau),\\
 g_-&= dx^1 \otimes dx^1 + dx^2 \otimes dx^2- \eta(\tau) \otimes \eta(\tau).
%g_0&= 4\tau^2dx^1 \otimes dx^1 -dx^2 \otimes dx^2 + 2dx^2 \otimes \eta(\tau).
\end{aligned}
\end{equation}
From now on, we consider $\Nil(\tau)$ furnished with the metric $g_-$.  Let $H$ be a non-zero constant. As proved in \cite{BK}, any maximal surface $f_{\mathrm{Nil}}= (f^1,f^2,f^3)$ in $\Nil(H)$ can be locally represented by the Kenmotsu-type representation formula
\begin{equation}\label{eq:Kenmotsu_Nil}
f_{\mathrm{Nil}}(z) =\frac{2}{H}\Re \int^z (1+g^2, i(1-g^2),  2g -H f^2(1+g^2)+H f^1 i(1-g^2)) \omega
\end{equation}
for a complex valued function $g$ satisfying the harmonic map equation into $\mathbb{S}^2\simeq \mathbb{C}\cup \{\infty \}$
\begin{equation}\label{eq: harmonic1}
g_{z\bar{z}} - \frac{2\bar{g}}{1+|g|^2} g_z g_{\bar{z}} = 0,
\end{equation}
and the $1$-form $\omega=\hat\omega dz$ defined by $\hat\omega = -i \bar{g}_{z} / (1+|g|^2)^2$.

The same data $(g, \omega)$ induces a CMC $H$ surface $f_E$

\begin{equation}\label{eq:Kenmotsu_E}
f_E(z) = \frac{2}{H} \Re \int^z (1+g^2, i(1-g^2), -2ig) \omega.
\end{equation}
Here, we intentionally use the same notation $f_E$ as in \eqref{eq:WeierstrassEnneper}.

The surface $f_{\mathrm{Nil}}$ may have a singular point. Hence, following Definition \ref{def:maxface1}, we also introduce the following notion of maximal surfaces in $\Nil(H)$ with singular points:

\begin{definition}
In the above setting, if
\begin{itemize}
\item $ds_E^2=\dfrac{4}{H^2}\left( 1+|g|^2\right)^2|\omega|^2$ gives a positive definite metric, and 
\item $ds_{\mathrm{Nil}}^2=\dfrac{4}{H^2}\left( 1-|g|^2\right)^2|\omega|^2$ does not vanish identically.
\end{itemize}
the surface $f_{\mathrm{Nil}}$ in \eqref{eq:Kenmotsu_Nil} is called a {\it maxface} in $\Nil(H)$
\end{definition}

We also call the CMC $H$ surface $f_E$ corresponding to a maxface $f_{\mathrm{Nil}}$ via \eqref{eq:Kenmotsu_E} the {\it dual} CMC $H$ surface. The metrics $ds_E^2$ and $ds_{\mathrm{Nil}}^2$ are those of $f_E$ and $f_{\mathrm{Nil}}$ whenever they are well-defined, respectively.
By definition, the set of singular points of $f_{\mathrm{Nil}}$ is given $\{z\in \Sigma \mid |g|=1\}$. 

By an argument similar to that in the previous section, Theorem \ref{thm:DarbouxInv} remains valid for the maxface $f_{\mathrm{Nil}}$, after replacing $f_L$ with $f_{\mathrm{Nil}}$. 
Therefore, by Corollary \ref{cor:vertexthm}, we obtain the following statement, which improves the estimate in Theorem 6.4 of \cite{BK}. 

\begin{corollary}[Four vertex-like theorem on maxfaces in $\Nil(H)$]\label{cor:vertex_maxface2}
If a closed non-degenerate equatorial curve $\gamma_E=f_E\circ \gamma$ of a CMC $H$ surface $f_E$ in \eqref{eq:Kenmotsu_E} bounds a disc $\Sigma$, then the corresponding maxface $f_{\mathrm{Nil}}$ has at least $2(I+2)$ singular points at which $f_{\mathrm{Nil}}$ is not a front along $\gamma$. In particular, $f_{\mathrm{Nil}}$ has at least four such singular points along $\gamma$.
\end{corollary}

\begin{remark}
Comparing Corollaries \ref{cor:vertex_maxface} and \ref{cor:vertex_maxface2}, we note that, in the case of maximal surfaces in $\Nil(H)$, Corollary \ref{cor:vertexthm} yields only an estimate for the number of non-degenerate singular points which are not fronts. This is because, for an equatorial curve $\gamma_E$ on the dual CMC $H$ surface $f_E$, one can estimate the number of zeros of $\kappa_n^H=\kappa_n-H$ and $\tau_g$, but not the number of zeros of $\kappa_n$ itself.

In fact, Lemma \ref{lemma:criteria2} and Theorem \ref{thm:DarbouxInv} remain valid with $f_L$ replaced by $f_{\mathrm{Nil}}$.  Moreover, a singular point satisfying $\kappa_n^H=0$ and $\tau_g\neq0$ corresponds to a point with $\kappa_n=H\neq0$ and $\tau_g\neq0$, and hence is a cuspidal edge.

\end{remark}
%%%%%%

%%%%%%

\begin{example}\label{ex:CMC}
Let $n\ge1$, and let $f_H=f_H(z):\mathbb C\to\mathbb E^3$, $H\ne0$, be the Smyth immersion of constant mean curvature $H$ obtained by the deformation of the Enneper's minimal surface of order $n$ with Weierstrass data
$\omega=dz$ and $g=z^n$ discussed in \cite[Theorem~1.1 and Example~5.4]{BD}.

For the unit normal vector field $N_{H}$ of $f_H$, we define the function
\[
F(H,r,\theta):=\langle N_H(re^{i\theta}), e_3 \rangle,\quad z=re^{i\theta}.
\] 

Since $N_0$ is written as \eqref{eq:normal}, we have $F(0,1, \theta)=0$ and $F_r(0,1,\theta)=n\neq 0$. 
Hence, by the implicit function theorem, there exists a function $\rho_H(\theta)$ such that 
\[
F(H,\rho_H(\theta), \theta)=0,\quad \theta \in [0,2\pi]
\]
near $r=1$ and $H=0$. 
In particular, we have the closed equatorial curve $\gamma_H(\theta)=\rho_H(\theta)e^{i\theta}$ for sufficiently small $H$. 

As proved in \cite{BD}, the Smyth surfaces $f_H$ converge analytically to the Enneper minimal surface
$f_0$ of order $n$ as $H\to 0$, with the Hopf differential kept fixed. In particular, the Darboux frame invariants of
$f_H$ converge to those of $f_0$.
Thus, for sufficiently small $H$, the numbers of zeros of the Darboux invariants along the equatorial curve of $f_H$ and the numbers of the corresponding singularities on the associated maximal surface are exactly the same as those in Example \ref{ex:Enneper}. See also Figure \ref{Fig:CMC}.

\begin{figure}[h]
%\vspace{-2.0cm}
\begin{center}
 \begin{tabular}{{c@{\hspace{-10mm}}c}}
\hspace{-0mm}   \resizebox{6.0cm}{!}{\includegraphics[clip,scale=0.30,bb=0 0 555 549]{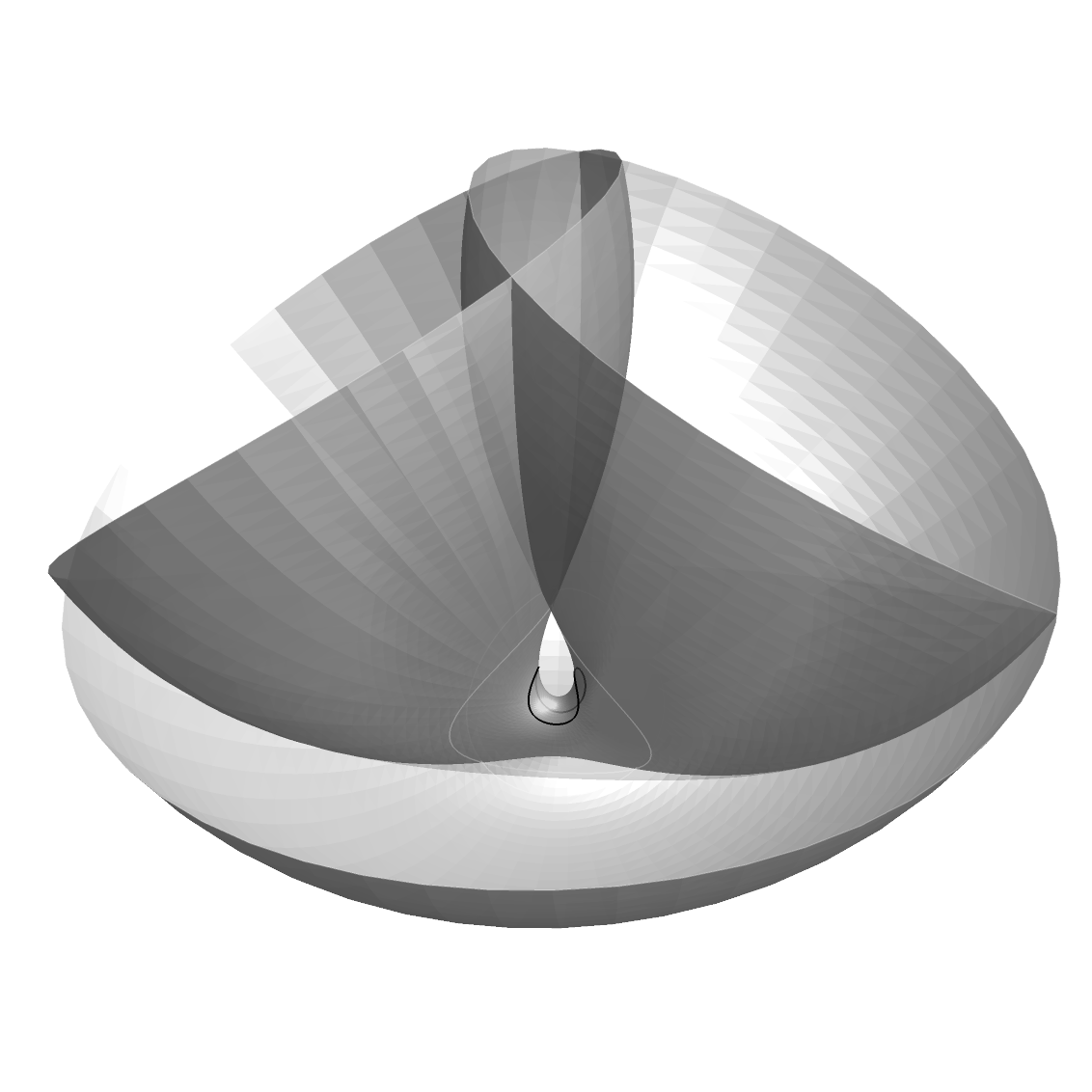}}&
 \hspace{+20mm} 
\resizebox{6.0cm}{!}{\includegraphics[clip,scale=0.30,bb=0 0 555 549]{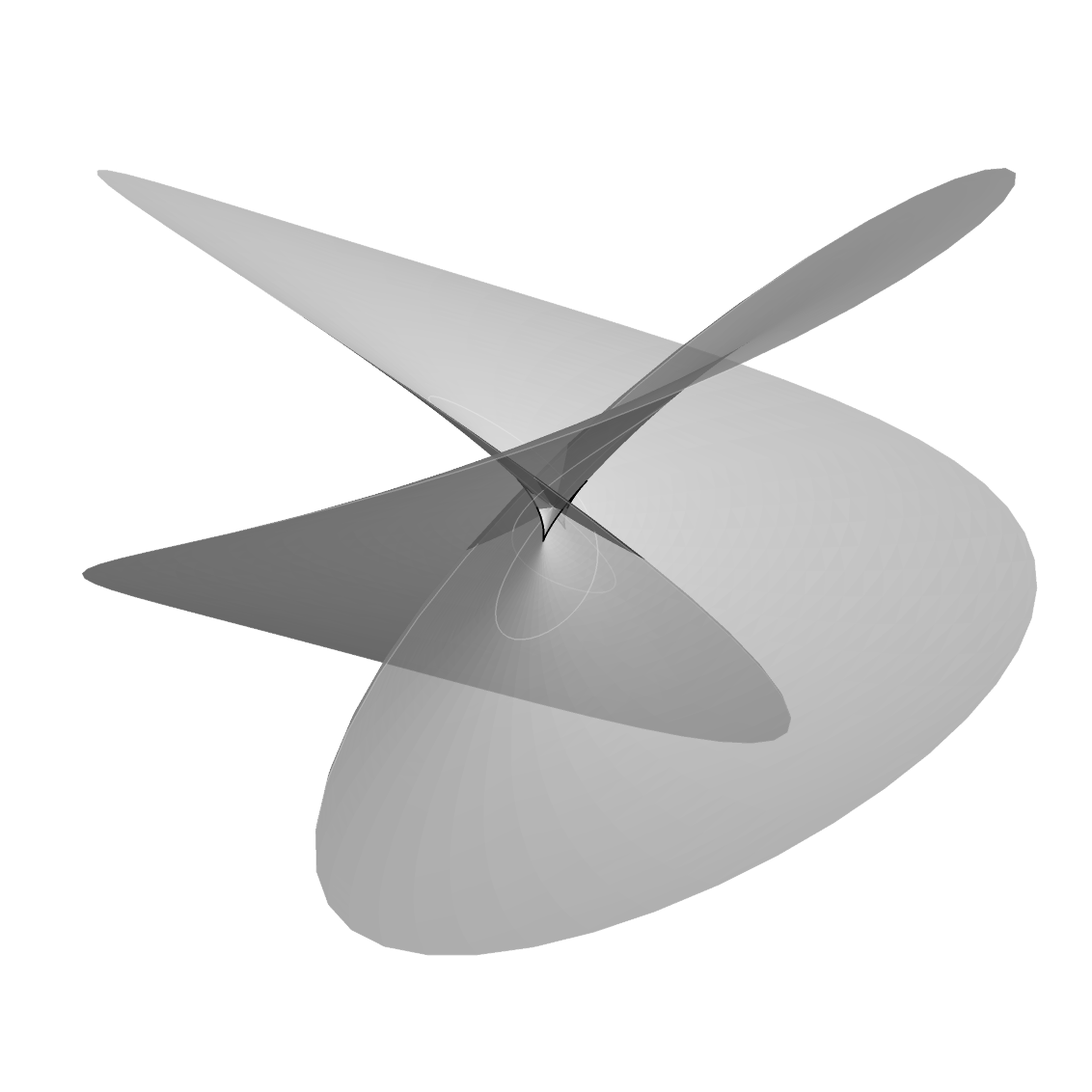}} 
 % {\hspace{-15mm}\footnotesize  timelike CMC $H=1$ B-scroll $f_L$ in $\mathbb{L}^3$} &
  %{\hspace{-35mm}\footnotesize  timelike minimal B-scroll type surface $f$ in $\Nil(1)$}
 \end{tabular}
 \caption{A Smyth surface in $\mathbb{E}^3$ with constant mean curvature $H=0.06$ (left) and the corresponding maximal surface in $\Nil(H)$ (right).}
 \label{Fig:CMC}
\end{center}
\end{figure}

\end{example}

%\section*{Acknowledgement}
\medskip
\noindent\textbf{Acknowledgments.}
The authors would like to thank Atsufumi Honda for valuable comments and discussions.
%\begin{acknowledgements}
%\end{acknowledgements}
%%%%%%%%%%%%%%%%%%%%%%%%%%%%%%%%%%

%%%%%%%%%%%%%%%

\end{document}